\documentclass[11pt,a4paper]{article}

\usepackage[a4paper, margin=2.5cm]{geometry}
\usepackage[T1]{fontenc}
\usepackage[english]{babel}
\usepackage{lmodern}
\usepackage{amsmath,amssymb,amsthm}
\usepackage{booktabs}
\usepackage{tikz}
\usetikzlibrary{arrows.meta, positioning, calc, decorations.markings}
\usepackage[hidelinks, unicode]{hyperref}

\theoremstyle{plain}
\newtheorem{theorem}{Theorem}[section]

\newtheorem{proposition}[theorem]{Proposition}

\theoremstyle{definition}
\newtheorem{definition}[theorem]{Definition}
\newtheorem{example}[theorem]{Example}

\theoremstyle{remark}
\newtheorem{remark}[theorem]{Remark}

\DeclareMathOperator{\Arg}{Arg}
\DeclareMathOperator{\Log}{Log}
\DeclareMathOperator{\sgn}{sgn}
\DeclareMathOperator{\spann}{span}

\title{Complex Idempotence, Branch Associators, and Hypercomplex Extensions of Iterated Logarithmic Operation Hierarchies}
\author{Uwe Heiber\thanks{University of Erfurt, Germany. E-mail: \texttt{uwe.heiber@uni-erfurt.de}}}
\date{\today}

\begin{document}
	
	\maketitle
	
	\begin{abstract}
		We investigate the analytic and algebraic continuation of the iterated logarithmic operation hierarchy $\{\mathrm{Op}_m^{(a)}\}_{m \in \mathbb{Z}}$ generated by $f_a(z) = \frac{1}{a}\ln(z)$ ($a > 0$) across the number systems $\mathbb{R} \longrightarrow \mathbb{C} \longrightarrow \mathbb{H}$. Over the reals, athiktion ($m=2$) possesses exactly two idempotent elements: the absorbing element $1$ and the neutral element $e^a$. We show that passing to the complex plane $\mathbb{C}$ expands these two real points, via the $2\pi i$-periodicity of the logarithm, into a countably infinite family of spiral-shaped complex idempotents $z_{n,\pm}$. Upon ascending further to the quaternions $\mathbb{H}$, the parameter set of logarithmic branches enlarges from the discrete set $\mathbb{Z}$ to the continuous product $S^2 \times \mathbb{Z}$, causing each non-trivial complex idempotent to inflate into a two-dimensional $S^2$-idempotence shell $\mathcal{I}_{n,\pm} \subset \mathbb{H}$. In addition, we establish the precise conditions governing the breakdown of commutativity and associativity as well as multi-step twisted distributivity in $\mathbb{C}$ and $\mathbb{H}$.
	\end{abstract}
	
	\section{Introduction}
	\label{sec:introduction}
	
	In the preceding articles \cite{heiber2026a,heiber2026b}, the bidirectional hierarchy of binary operations generated by iterating the scaled logarithm $f_a(z) = \frac{1}{a}\ln(z)$ ($a > 0$),
	\begin{equation}\label{eq:op_hierarchy_base}
		\mathrm{Op}_m^{(a)}[x,y] = f_a^{(-m)}\!\Bigl(f_a^{(m)}(x) + f_a^{(m)}(y)\Bigr)
		\qquad (m \in \mathbb{Z}),
	\end{equation}
	was investigated over the reals with respect to its operative mean representation and multi-step distributivity. On its real domain $\mathcal{D}_m \subseteq \mathbb{R}$, each level $\mathrm{Op}_m^{(a)}$ is commutative and associative and possesses exactly two idempotent elements ($\mathrm{Op}_m^{(a)}[x,x] = x$): its neutral element $n_{\mathrm{Op}_m}$ and its global absorbing element $d_{\mathrm{Op}_m}$.
	
	The central motif of the present work is the successive geometric inflation of this idempotent structure along the chain of number systems $\mathbb{R} \longrightarrow \mathbb{C} \longrightarrow \mathbb{H}$:
	\begin{equation}\label{eq:motif_chain}
		\begin{aligned}
			\{1, e^a\} \subset \mathbb{R}
			&\quad \xrightarrow{\;\;\mathbb{C}\;\;} \quad
			\text{discrete spiral family } \{z_{n,\pm}\}_{n \in \mathbb{Z}} \\
			&\quad \xrightarrow{\;\;\mathbb{H}\;\;} \quad
			\text{continuous } S^2\text{-shells } \{\mathcal{I}_{n,\pm}\}_{n \in \mathbb{Z}\setminus\{0\}}.
		\end{aligned}
	\end{equation}
	From two isolated real fixed points of athiktion ($m=2$), countably infinitely many spiral-shaped fixed points emerge in the complex plane; upon passing to the quaternions, the geometric parametrization of the branch set expands from $\mathbb{Z}$ to $S^2 \times \mathbb{Z}$, inflating these points into two-dimensional spherical shells inside four-dimensional quaternion space.
	
	\paragraph{Roadmap of Main Results.}
	The structure of this paper directly mirrors this geometric progression in two main steps and one structural application:
	\begin{enumerate}
		\item \textbf{Complex idempotents and branch transitions in $\mathbb{C}$ (Section~\ref{sec:complex_operations}):} We formulate the fundamental levels ($m \in \{-2,\dots,3\}$) in a branch-consistent manner on the Riemann surface of the logarithm, classify all complex idempotents $z_{n,\pm}$ of athiktion together with their asymptotic spiral law (Theorem~\ref{thm:complex_idempotents}), and outline as a side remark the inherited idempotents and branch associator of holothiktion ($m=3$, Proposition~\ref{prop:ho_compact_C}).
		\item \textbf{Quaternionic extension and $S^2$-idempotence shells in $\mathbb{H}$ (Section~\ref{sec:hypercomplex_structures}):} Using the branch parametrization $S^2 \times \mathbb{Z}$, we characterize the loss of commutativity and associativity in $\mathbb{H}$ (Theorem~\ref{thm:quat_symmetry_breaking}), prove the inflation into two-dimensional $S^2$-idempotence shells $\mathcal{I}_{n,\pm} \subset \mathbb{H}$ (Theorem~\ref{thm:quat_idempotence_spheres}), and demonstrate in Subsection~\ref{subsec:multistep_dist_H}, as an application of \cite{heiber2026b}, how multi-step twisted distributivity behaves in $\mathbb{H}$ (Theorem~\ref{thm:quat_multistep_dist}).
	\end{enumerate}
	
	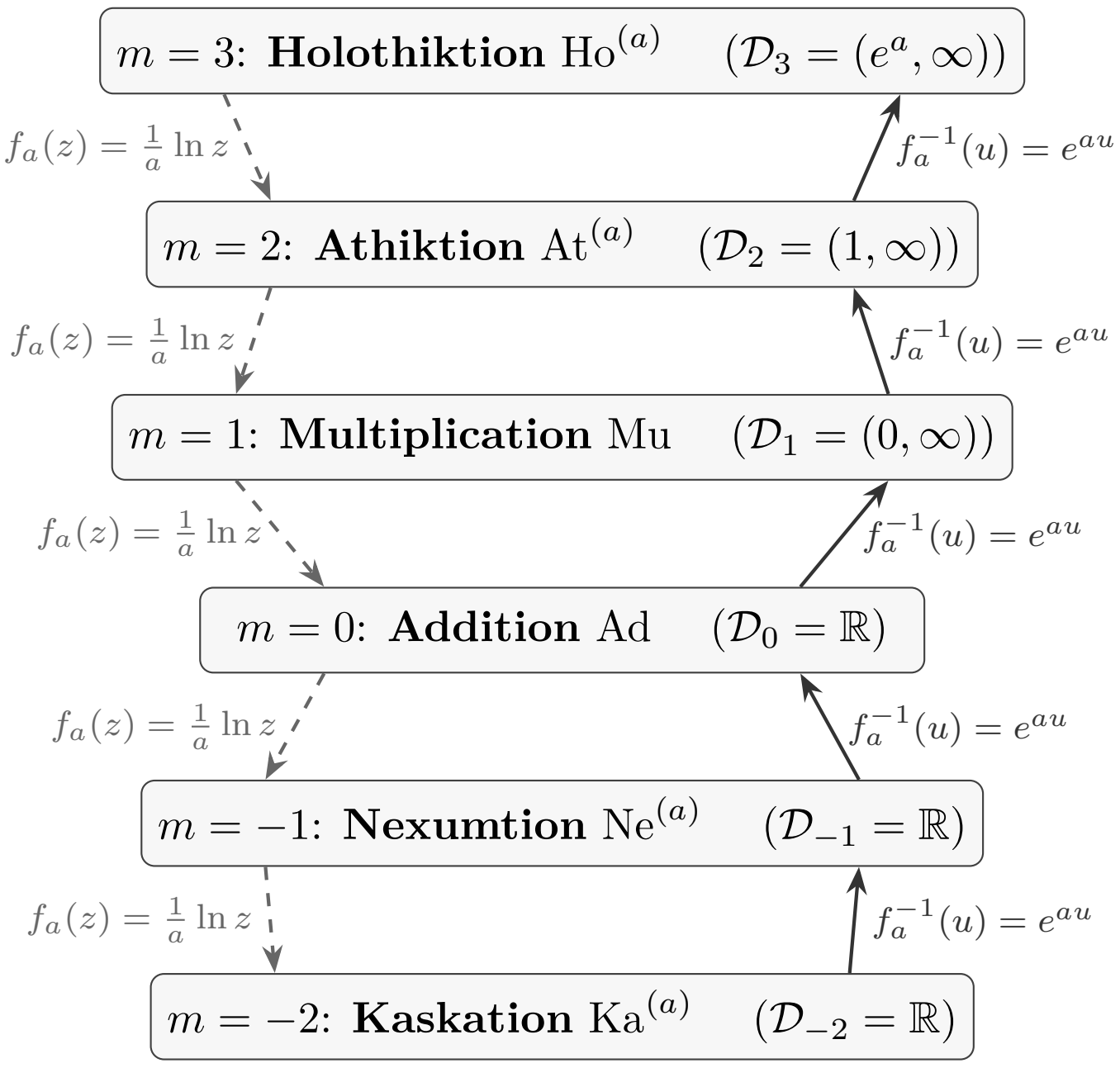
\begin{figure}[htbp]
		\centering
		\begin{tikzpicture}[
			node distance=0.85cm and 2.6cm,
			levelbox/.style={
				draw=black!75,
				rounded corners=3pt,
				minimum width=5.8cm,
				minimum height=0.68cm,
				align=center,
				font=\small,
				fill=black!3
			},
			uparr/.style={-{Stealth[length=2.2mm]}, thick, black!80},
			downarr/.style={-{Stealth[length=2.2mm]}, thick, dashed, black!60}
			]
			\node[levelbox] (m3)  {$m = 3$: \textbf{Holothiktion} $\mathrm{Ho}^{(a)}$ \quad ($\mathcal{D}_3 = (e^a, \infty)$)};
			\node[levelbox, below=of m3] (m2)  {$m = 2$: \textbf{Athiktion} $\mathrm{At}^{(a)}$ \quad ($\mathcal{D}_2 = (1, \infty)$)};
			\node[levelbox, below=of m2] (m1)  {$m = 1$: \textbf{Multiplication} $\mathrm{Mu}$ \quad ($\mathcal{D}_1 = (0, \infty)$)};
			\node[levelbox, below=of m1] (m0)  {$m = 0$: \textbf{Addition} $\mathrm{Ad}$ \quad ($\mathcal{D}_0 = \mathbb{R}$)};
			\node[levelbox, below=of m0] (mm1) {$m = -1$: \textbf{Nexumtion} $\mathrm{Ne}^{(a)}$ \quad ($\mathcal{D}_{-1} = \mathbb{R}$)};
			\node[levelbox, below=of mm1] (mm2) {$m = -2$: \textbf{Kaskation} $\mathrm{Ka}^{(a)}$ \quad ($\mathcal{D}_{-2} = \mathbb{R}$)};
			
			\foreach \low/\high in {mm2/mm1, mm1/m0, m0/m1, m1/m2, m2/m3} {
				\draw[uparr] (\low.north east) ++(-1.0cm,0) -- node[right, font=\scriptsize] {$f_a^{-1}(u) = e^{au}$} ($(\high.south east)+(-1.0cm,0)$);
				\draw[downarr] (\high.south west) ++(1.0cm,0) -- node[left, font=\scriptsize] {$f_a(z) = \frac{1}{a}\ln z$} ($(\low.north west)+(1.0cm,0)$);
			}
		\end{tikzpicture}
		\caption{Overview of the iterated logarithmic operation hierarchy $\{\mathrm{Op}_m^{(a)}\}_{m \in \mathbb{Z}}$ for $m \in \{-2,\dots,3\}$ showing the real domains $\mathcal{D}_m$ and the conjugation maps $f_a$ and $f_a^{-1}$.}
		\label{fig:hierarchy_overview}
	\end{figure}
	
	\section{Branch-Consistent Definition and Fixed-Point Structure in \texorpdfstring{$\mathbb{C}$}{C}}
	\label{sec:complex_operations}
	
	For $a > 0$, let $\Log_k(z) := \ln|z| + i\bigl(\Arg(z) + 2\pi k\bigr)$ ($k \in \mathbb{Z}$, $\Arg(z) \in (-\pi, \pi]$) denote the $k$-th branch of the natural logarithm on $\mathbb{C}^* := \mathbb{C} \setminus \{0\}$ \cite{aczel1966,baker1984}. The scaled branch function is given by
	\begin{equation}\label{eq:scaled_branch_log}
		f_{a;k}(z) := \frac{1}{a}\Log_k(z) = f_{a;0}(z) + \frac{2\pi i}{a}k.
	\end{equation}
	
	\begin{remark}[Generality of $a > 0$ and Convenience of Double-Fixed-Point Calibration]\label{rem:double_fixed_point}
		All main theorems in this paper hold without restriction for arbitrary positive scaling parameters $a \in \mathbb{R}_{>0}$; changing $a$ merely rescales the logarithmic base $b = e^a$. Our preference for the special calibration $a = \frac{\ln 2}{2}$ in numerical examples is purely an illustrative arithmetic convenience: since $(2,4)$ is the unique non-trivial integer solution to $x^y = y^x$ ($2^4 = 4^2 = 16$, so $\frac{\ln 2}{2} = \frac{\ln 4}{4}$), $2$ and $4$ become simultaneous fixed points of $f_{a;0}$ and $f_{a;0}^{-1}$ precisely when $a = \frac{\ln 2}{2}$, propagating the identity $2 + 2 = 2 \cdot 2 = 4$ through all levels $\mathrm{Op}_m^{(a)}[2,2] = 4$ ($m \in \mathbb{Z}$).
	\end{remark}
	
	\begin{definition}[Fundamental Levels of the Hierarchy in $\mathbb{C}$]\label{def:complex_base_levels}
		For $a > 0$, we define the branch-parametrized operations of levels $m \in \{-2, -1, 0, 1, 2, 3\}$ on their respective regularity domains by:
		\begin{align}
			\mathrm{Ka}_{k_1, k_2}^{(a)}[x,y] &:= \frac{1}{a}\Log_{k_2}\!\left(\frac{1}{a}\Log_{k_1}\!\bigl(e^{a e^{ax}} + e^{a e^{ay}}\bigr)\right)
			\quad (m = -2, \text{ kaskation}), \label{eq:def_ka_C} \\
			\mathrm{Ne}_{k}^{(a)}[x,y] &:= \frac{1}{a}\Log_k\!\bigl(e^{ax} + e^{ay}\bigr)
			\quad (m = -1, \text{ nexumtion}), \label{eq:def_ne_C} \\
			\mathrm{Ad}[x,y] &:= x + y \quad (m = 0), \qquad
			\mathrm{Mu}[x,y] := x \cdot y \quad (m = 1), \label{eq:def_ad_mu_C} \\
			\mathrm{At}_{k_x, k_y}^{(a)}[x,y] &:= \exp\!\left(\frac{1}{a}\Log_{k_x}(x)\Log_{k_y}(y)\right)
			\quad (m = 2, \text{ athiktion}), \label{eq:def_at_C} \\
			\mathrm{Ho}_{(k_x,\ell_x),(k_y,\ell_y)}^{(a)}[x,y] &:= \exp\!\Biggl(a \exp\!\biggl(\frac{1}{a}\,\Log_{\ell_x}\!\Bigl(\frac{1}{a}\Log_{k_x}(x)\Bigr)\,\Log_{\ell_y}\!\Bigl(\frac{1}{a}\Log_{k_y}(y)\Bigr)\biggr)\Biggr) \notag \\
			&\qquad (m = 3, \text{ holothiktion}). \label{eq:def_ho_C}
		\end{align}
		Here, the singular loci $e^{a e^{ax}} + e^{a e^{ay}} \in \{0, 1\}$ in \eqref{eq:def_ka_C}, $e^{ax} + e^{ay} = 0$ in \eqref{eq:def_ne_C}, the origin $0$ in \eqref{eq:def_at_C}, and the set $\{0, 1\}$ in \eqref{eq:def_ho_C} are excluded.
	\end{definition}
	
	\begin{example}[$\Phi_{2;0}$-Twisted Distributivity Between Addition and Athiktion in $\mathbb{C}$]\label{ex:complex_multistep_dist}
		In \cite{heiber2026b}, it was shown over the reals that addition ($m=0$) and athiktion ($m=2$) satisfy the twisted distributive law $\Phi_2(\mathrm{At}[x,y]) + \Phi_2(\mathrm{At}[x,z]) = \Phi_2(\mathrm{At}[x, y \cdot z])$ under the bridge map $\Phi_2 = f_a$. In the complex plane, this identity carries over to the principal branch $\Phi_{2;0}(w) := f_{a;0}(w) = \frac{1}{a}\Log_0(w)$ as long as no principal-branch crossing occurs. For $a = \frac{\ln 2}{2}$ ($f_{a;0}(w) = \frac{2}{\ln 2}\Log_0(w)$) and the triple
		\[
		x = 2, \qquad y = 2\,e^{i\pi/6}, \qquad z = 4\,e^{i\pi/3},
		\]
		we have $\Log_0(2) = \ln 2$, $\Log_0(y) = \ln 2 + i\frac{\pi}{6}$, and $\Log_0(z) = 2\ln 2 + i\frac{\pi}{3}$. Since $\frac{1}{a}\Log_0(2) = 2$, it follows that $\mathrm{At}_{0,0}^{(a)}[2, w] = \exp(2\Log_0(w)) = w^2$, so the left-hand side yields
		\begin{align*}
			\Phi_{2;0}\bigl(\mathrm{At}_{0,0}^{(a)}[2,y]\bigr) + \Phi_{2;0}\bigl(\mathrm{At}_{0,0}^{(a)}[2,z]\bigr)
			&= \Phi_{2;0}\bigl(4\,e^{i\pi/3}\bigr) + \Phi_{2;0}\bigl(16\,e^{i2\pi/3}\bigr) \\
			&= \left(4 + \frac{2\pi i}{3\ln 2}\right) + \left(8 + \frac{4\pi i}{3\ln 2}\right)
			= 12 + \frac{2\pi i}{\ln 2}.
		\end{align*}
		On the right-hand side, $y \cdot z = 8\,e^{i\pi/2}$ gives $\mathrm{At}_{0,0}^{(a)}[2, y \cdot z] = 64\,e^{i\pi}$ (with principal argument $\pi \in (-\pi,\pi]$) and thus identically
		\[
		\Phi_{2;0}\bigl(\mathrm{At}_{0,0}^{(a)}[2, y \cdot z]\bigr)
		= \frac{2}{\ln 2}\bigl(6\ln 2 + i\pi\bigr)
		= 12 + \frac{2\pi i}{\ln 2}.
		\]
	\end{example}
	
	\subsection{Complex Idempotents of Athiktion and Structure of Holothiktion}
	
	Whereas over the reals $\mathrm{At}[x,x] = x$ is solved solely by the absorbing element $x = 1$ and the neutral element $x = e^a$, the periodicity of $\exp$ in $\mathbb{C}^*$ generates an infinite family of non-trivial idempotent elements:
	
	\begin{theorem}[Classification of All Complex Athiktion Idempotents]\label{thm:complex_idempotents}
		Let $a > 0$. An element $z \in \mathbb{C}^*$ satisfies the idempotence equation $\mathrm{At}_{k_z, k_z}^{(a)}[z,z] = z$ on a branch $k_z \in \mathbb{Z}$ if and only if $z = \exp(w_{n,\pm})$ for some $n \in \mathbb{Z}$ with
		\begin{equation}\label{eq:at_idempotent_w}
			w_{n,\pm} = \frac{a}{2} \pm \sqrt{\frac{a^2}{4} + 2\pi i a n},
		\end{equation}
		where the required branch index $k_z \in \mathbb{Z}$ is uniquely determined by the decomposition $\operatorname{Im}(w_{n,\pm}) \in (-\pi + 2\pi k_z, \pi + 2\pi k_z]$, i.e., $k_z = \left\lfloor \frac{\operatorname{Im}(w_{n,\pm}) + \pi}{2\pi} \right\rfloor$. For $n = 0$, one recovers the two trivial real fixed points $z_{0,-} = 1$ (absorbing element) and $z_{0,+} = e^a$ (neutral element); for every $n \in \mathbb{Z} \setminus \{0\}$, two non-trivial complex idempotents arise:
		\begin{equation}\label{eq:at_idempotent_polar}
			z_{n,\pm} = \exp\!\left(\frac{a}{2} \pm R_n\right)\exp\!\bigl(\pm i \sgn(n) I_n\bigr),
		\end{equation}
		with
		\begin{equation}\label{eq:at_idempotent_RI}
			R_n := \frac{1}{\sqrt{2}}\sqrt{\sqrt{\frac{a^4}{16} + 4\pi^2 a^2 n^2} + \frac{a^2}{4}}, \qquad
			I_n := \frac{1}{\sqrt{2}}\sqrt{\sqrt{\frac{a^4}{16} + 4\pi^2 a^2 n^2} - \frac{a^2}{4}}.
		\end{equation}
		In particular, as $|n| \to \infty$, the points $z_{n,\pm}$ obey the asymptotic spiral law
		\begin{equation}\label{eq:at_idempotent_asymptotics}
			\begin{aligned}
				|z_{n,\pm}| &= \exp\!\Bigl(\pm\sqrt{\pi a |n|} + \tfrac{a}{2} + \mathcal{O}(|n|^{-1})\Bigr), \\
				\arg(z_{n,\pm}) &\equiv \pm\sgn(n)\sqrt{\pi a |n|} + \mathcal{O}(|n|^{-1}) \pmod{2\pi}.
			\end{aligned}
		\end{equation}
	\end{theorem}
	
	\begin{proof}
		Setting $w := \Log_{k_z}(z)$, we have $z = e^w$ and $\mathrm{At}_{k_z, k_z}^{(a)}[z,z] = \exp(w^2/a)$. The equation $\exp(w^2/a) = \exp(w)$ is equivalent to $\frac{w^2}{a} - w = 2\pi i n$ ($n \in \mathbb{Z}$), i.e., $w^2 - a w - 2\pi i a n = 0$, which immediately yields \eqref{eq:at_idempotent_w}. Writing the complex square root as $\sqrt{\frac{a^2}{4} + 2\pi i a n} = R_n + i \sgn(n) I_n$ with $R_n, I_n \ge 0$, squaring gives $R_n^2 - I_n^2 = \frac{a^2}{4}$ and $2 R_n I_n = 2\pi a |n|$, from which \eqref{eq:at_idempotent_RI} and \eqref{eq:at_idempotent_polar} follow. As $|n| \to \infty$, Taylor expansion yields $\sqrt{\frac{a^4}{16} + 4\pi^2 a^2 n^2} = 2\pi a |n| + \mathcal{O}(|n|^{-1})$, so $R_n, I_n = \sqrt{\pi a |n|} + \mathcal{O}(|n|^{-1})$, establishing \eqref{eq:at_idempotent_asymptotics}. Under the principal-value convention $\Arg(z) \in (-\pi, \pi]$, the condition $\Log_{k_z}(z_{n,\pm}) = w_{n,\pm}$ enforces $\operatorname{Im}(w_{n,\pm}) \in (-\pi + 2\pi k_z, \pi + 2\pi k_z]$ and thus the stated formula for $k_z$.
	\end{proof}
	
	\begin{remark}[Comparison with Transcendental Exponential Fixed Points and the Lambert $W$ Function]\label{rem:lambert_w_comparison}
		In complex dynamics, ordinary exponential fixed-point equations such as $e^{az} = z$ require transcendental solutions expressed via the branches $W_n$ of the Lambert $W$ function \cite{baker1984,corless1996}. By contrast, the bilinear logarithmic coupling of athiktion reduces the idempotence problem on each branch sheet $n \in \mathbb{Z}$ to the closed quadratic equation $w^2 - aw - 2\pi i a n = 0$, making the explicit representation \eqref{eq:at_idempotent_polar}--\eqref{eq:at_idempotent_RI} and the square-root spiral law \eqref{eq:at_idempotent_asymptotics} directly accessible.
	\end{remark}
	
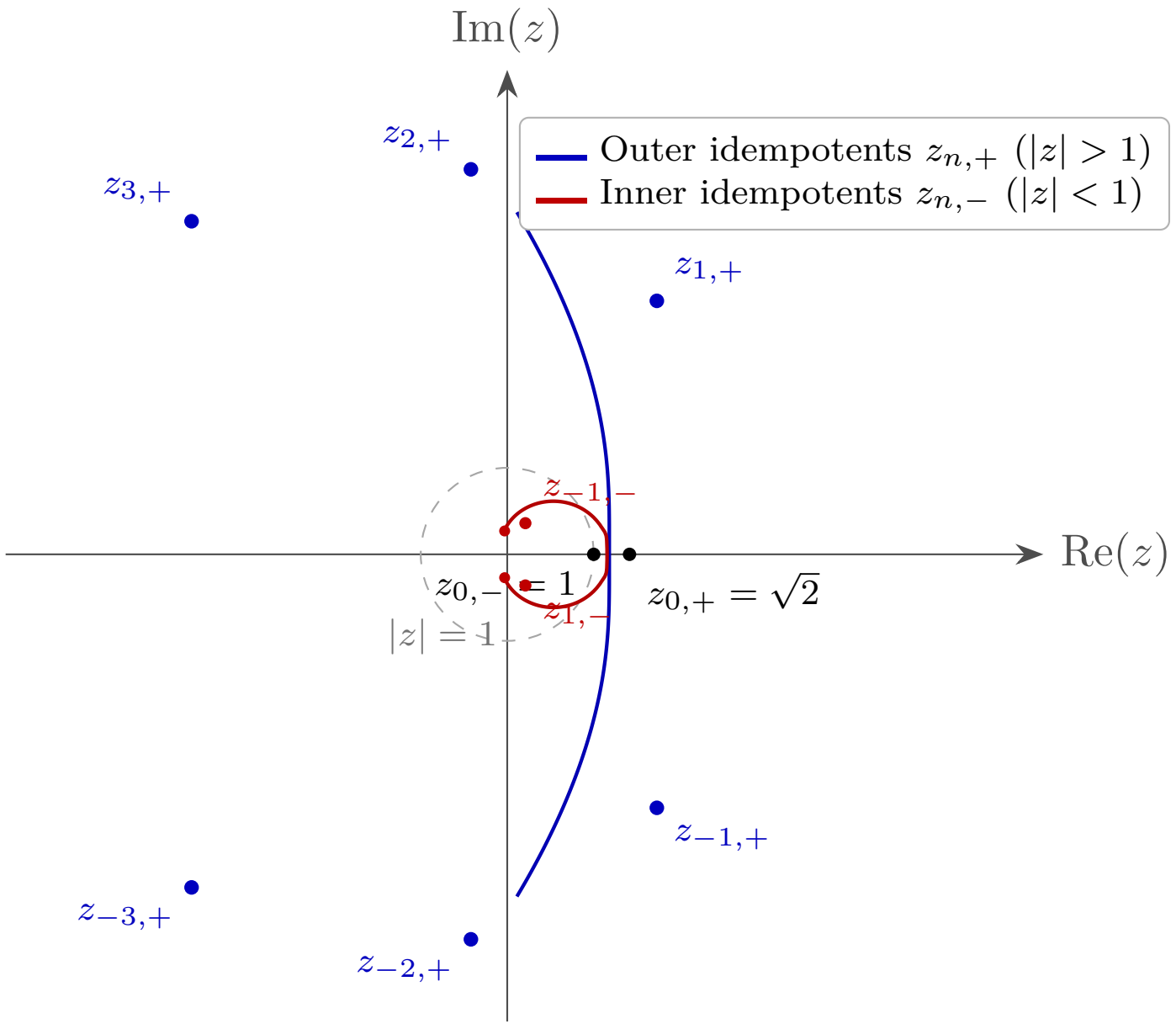
\begin{figure}[htbp]
		\centering
		\begin{tikzpicture}[scale=0.68]
			\draw[-{Stealth[length=2.2mm]}, black!70] (-5.8,0) -- (6.2,0) node[right, font=\small] {$\operatorname{Re}(z)$};
			\draw[-{Stealth[length=2.2mm]}, black!70] (0,-5.4) -- (0,5.6) node[above, font=\small] {$\operatorname{Im}(z)$};
			
			\draw[dashed, black!35] (0,0) circle (1.0cm);
			\node[font=\scriptsize, black!55] at (-0.75,-0.95) {$|z|=1$};
			
			\draw[smooth, thick, blue!70!black, domain=-2.2:2.2, samples=120]
			plot ({1.18*exp(0.55*abs(\x))*cos(deg(1.04*sqrt(abs(\x))))},
			{1.18*exp(0.55*abs(\x))*sin(deg(1.04*(\x >= 0 ? 1 : -1)*sqrt(abs(\x))))});
			
			\draw[smooth, thick, red!70!black, domain=-3:3, samples=120]
			plot ({1.18*exp(-0.55*abs(\x))*cos(deg(-1.04*sqrt(abs(\x))))},
			{1.18*exp(-0.55*abs(\x))*sin(deg(-1.04*(\x >= 0 ? 1 : -1)*sqrt(abs(\x))))});
			
			\fill[black] (1.0,0) circle (2.2pt) node[below left, font=\scriptsize] {$z_{0,-}=1$};
			\fill[black] (1.414,0) circle (2.2pt) node[below right, font=\scriptsize] {$z_{0,+}=\sqrt{2}$};
			
			\fill[blue!75!black] (1.73, 2.93) circle (2.4pt) node[above right, font=\scriptsize] {$z_{1,+}$};
			\fill[blue!75!black] (1.73,-2.93) circle (2.4pt) node[below right, font=\scriptsize] {$z_{-1,+}$};
			\fill[blue!75!black] (-0.42, 4.45) circle (2.4pt) node[above left, font=\scriptsize] {$z_{2,+}$};
			\fill[blue!75!black] (-0.42,-4.45) circle (2.4pt) node[below left, font=\scriptsize] {$z_{-2,+}$};
			\fill[blue!75!black] (-3.65, 3.85) circle (2.4pt) node[above left, font=\scriptsize] {$z_{3,+}$};
			\fill[blue!75!black] (-3.65,-3.85) circle (2.4pt) node[below left, font=\scriptsize] {$z_{-3,+}$};
			
			\fill[red!75!black] (0.21,-0.36) circle (2.0pt) node[below right, font=\scriptsize] {$z_{1,-}$};
			\fill[red!75!black] (0.21, 0.36) circle (2.0pt) node[above right, font=\scriptsize] {$z_{-1,-}$};
			\fill[red!75!black] (-0.03,-0.27) circle (1.8pt);
			\fill[red!75!black] (-0.03, 0.27) circle (1.8pt);
			
			\node[draw=black!30, fill=white, rounded corners=2pt, align=left, font=\scriptsize] at (3.9, 4.4) {
				\textcolor{blue!75!black}{\rule{0.4cm}{1.2pt}} Outer idempotents $z_{n,+}$ ($|z|>1$)\\
				\textcolor{red!75!black}{\rule{0.4cm}{1.2pt}} Inner idempotents $z_{n,-}$ ($|z|<1$)
			};
		\end{tikzpicture}
		\caption{Geometric distribution of the complex athiktion idempotents $z_{n,\pm}$ ($n \in \mathbb{Z}$) in the complex plane for $a = \frac{\ln 2}{2}$ (schematic logarithmic radial scaling to display both spiral families simultaneously). For $n=0$, one obtains the two real fixed points $1$ and $\sqrt{2}$; for $n \neq 0$, two counter-rotating spiral branches emerge outside and inside the unit circle.}
		\label{fig:complex_idempotents}
	\end{figure}

	\begin{example}[Complex Idempotents Under the Double-Fixed-Point Calibration $a = \frac{\ln 2}{2}$]\label{ex:complex_idempotents_num}
		For $a = \frac{\ln 2}{2} \approx 0.346574$ and $n = 1$, equations \eqref{eq:at_idempotent_RI} give $R_1 \approx 1.05077$ and $I_1 \approx 1.03639$. Since $|I_1| < \pi$, both solutions lie on the principal branch $k_z = 0$:
		\begin{align*}
			z_{1,+} &= \exp(0.17329 + 1.05077)\,e^{i \cdot 1.03639} \approx 1.7327 + 2.9267\,i, \\
			z_{1,-} &= \exp(0.17329 - 1.05077)\,e^{-i \cdot 1.03639} \approx 0.2119 - 0.3578\,i.
		\end{align*}
		For $z_{1,+}$, we have $w_{1,+} = \Log_0(z_{1,+}) \approx 1.22406 + 1.03639\,i$ and $\frac{w_{1,+}^2}{a} = w_{1,+} + 2\pi i$, confirming $\mathrm{At}_{0,0}^{(a)}[z_{1,+}, z_{1,+}] = \exp(w_{1,+} + 2\pi i) = z_{1,+}$. Figure~\ref{fig:complex_idempotents} illustrates the spatial distribution of the first fixed-point pairs $z_{n,\pm}$ in the complex plane.
	\end{example}
	
	\begin{proposition}[Side Result: Idempotents and Branch Associator of Holothiktion ($m=3$) in $\mathbb{C}$]\label{prop:ho_compact_C}
		For the doubly upward-conjugated level $\mathrm{Ho}^{(a)}$ in \eqref{eq:def_ho_C}, setting $U_w := \Log_{\ell_w}\!\bigl(\frac{1}{a}\Log_{k_w}(w)\bigr)$ ($w \in \mathbb{C} \setminus \{0,1\}$), the following structural properties hold:
		\begin{enumerate}
			\item[(i)] \textbf{Inherited idempotents:} A point $z = \exp(a e^u)$ satisfies $\mathrm{Ho}_{(k,\ell),(k,\ell)}^{(a)}[z,z] = z$ if and only if $\exp(u^2/a) = e^u + \frac{2\pi i}{a} m$ for some $m \in \mathbb{Z}$. In particular, for $m = 0$, every athiktion idempotent $w_{n,\pm}$ from Theorem~\ref{thm:complex_idempotents} generates a complex idempotent of holothiktion via $z = \exp(a w_{n,\pm})$.
			\item[(ii)] \textbf{Associativity under branch transitions:} Whereas the complex associator $\omega_2(x,z)$ of athiktion \cite{heiber2026a} is independent of the middle operand $y$, for holothiktion this holds only on the outer principal branch ($k_{xy} = k_{yz} = 0$, where $\frac{1}{a}(\ell_{xy}U_z - \ell_{yz}U_x) \in \mathbb{Z}$ ensures associativity). Whenever $k_{xy} \neq 0$, a nonlinear coupling appears in $\Log_{\ell_{xy}}\!\bigl(\exp(\frac{1}{a}U_x U_y) + \frac{2\pi i}{a}k_{xy}\bigr)$, so that the associator depends on all three operands $(x,y,z)$.
		\end{enumerate}
	\end{proposition}
	
	\begin{proof}
		Substituting $z = \exp(a e^u)$ into \eqref{eq:def_ho_C}, the $2\pi i$-periodicity of the exponential function yields
		\begin{align*}
			\exp\bigl(a \exp(u^2/a)\bigr) = \exp(a e^u)
			&\iff a\exp(u^2/a) = a e^u + 2\pi i m \quad (m \in \mathbb{Z}) \\
			&\iff \exp(u^2/a) = e^u + \frac{2\pi i}{a}m,
		\end{align*}
		which proves (i). For (ii), applying $\frac{1}{a}\Log_{k_{xy}}$ to $\mathrm{Ho}[x,y] = \exp(a \exp(\frac{1}{a}U_x U_y))$ gives $\exp(\frac{1}{a}U_x U_y) + \frac{2\pi i}{a}k_{xy}$, which linearizes under the second logarithm $\Log_{\ell_{xy}}$ to $\frac{1}{a}U_x U_y + 2\pi i \ell_{xy}$ precisely when $k_{xy} = 0$.
	\end{proof}
	
	\section{Generalization to Quaternions (\texorpdfstring{$\mathbb{H}$}{H})}
	\label{sec:hypercomplex_structures}
	
	\subsection{Continuous Branch Sphere \texorpdfstring{$S^2 \times \mathbb{Z}$}{S\^{}2 x Z} and Definition of Operations}
	
	Every non-zero quaternion $q = q_0 + \mathbf{v} \in \mathbb{H}^*$ ($q_0 \in \mathbb{R}$, $\mathbf{v} \in \mathbb{R}^3$) admits the polar representation
	\begin{equation}\label{eq:quat_polar}
		q = |q|\,\exp(\mathbf{u}_q \theta_q) = |q|\bigl(\cos\theta_q + \mathbf{u}_q \sin\theta_q\bigr),
		\qquad \theta_q := \arccos\!\left(\frac{q_0}{|q|}\right) \in [0, \pi],
	\end{equation}
	where $\mathbf{u}_q = \frac{\mathbf{v}}{\|\mathbf{v}\|} \in S^2$ ($\mathbf{u}_q^2 = -1$) is uniquely determined for $\mathbf{v} \neq \mathbf{0}$, while on the real axis ($\mathbf{v} = \mathbf{0}$) every unit direction $\mathbf{u} \in S^2$ is admissible \cite{altmann2005,kuipers1999}. Whereas the complex exponential map $\exp : \mathbb{C} \to \mathbb{C}^*$ has discrete fibers of type $\mathbb{Z}$, the geometric parameter set of logarithmic branches enlarges upon passing to $\mathbb{H}^*$ to the continuous product $S^2 \times \mathbb{Z}$:
	\begin{equation}\label{eq:quat_branch_log}
		\Log_{\mathbf{u}, k}(q) := \ln|q| + \mathbf{u}\bigl(\theta_q + 2\pi k\bigr)
		\qquad (k \in \mathbb{Z}, \;\; \mathbf{u} = \mathbf{u}_q \text{ for } q \notin \mathbb{R}, \;\; \mathbf{u} \in S^2 \text{ for } q \in \mathbb{R}^*).
	\end{equation}
	
	\begin{definition}[Fundamental Levels of the Hierarchy in $\mathbb{H}$]\label{def:quat_base_levels}
		Writing $f_{a;\mathbf{u},k}(q) := \frac{1}{a}\Log_{\mathbf{u},k}(q)$ ($a > 0$), we define the operations in $\mathbb{H}$ on their regularity domains analogously to Definition~\ref{def:complex_base_levels}:
		\begin{align}
			\mathrm{Ka}_{(\mathbf{u}_1,k_1),(\mathbf{u}_2,k_2)}^{(a)}[p,q] &:= \frac{1}{a}\Log_{\mathbf{u}_2,k_2}\!\left(\frac{1}{a}\Log_{\mathbf{u}_1,k_1}\!\bigl(e^{a e^{ap}} + e^{a e^{aq}}\bigr)\right), \label{eq:def_ka_H} \\
			\mathrm{Ne}_{\mathbf{u},k}^{(a)}[p,q] &:= \frac{1}{a}\Log_{\mathbf{u},k}\!\bigl(e^{ap} + e^{aq}\bigr), \label{eq:def_ne_H} \\
			\mathrm{Ad}[p,q] &:= p + q, \qquad \mathrm{Mu}[p,q] := p \cdot q, \label{eq:def_ad_mu_H} \\
			\mathrm{At}_{(\mathbf{u}_p,k_p),(\mathbf{u}_q,k_q)}^{(a)}[p,q] &:= \exp\!\left(\frac{1}{a}\Log_{\mathbf{u}_p,k_p}(p)\,\Log_{\mathbf{u}_q,k_q}(q)\right), \label{eq:def_at_H}
		\end{align}
		and, for level $m = 3$,
		\begin{equation}\label{eq:def_ho_H}
			\begin{aligned}
				&\mathrm{Ho}_{\alpha_p, \alpha_q}^{(a)}[p,q] \\
				&\quad := \exp\!\Biggl(a \exp\!\biggl(\frac{1}{a}\,\Log_{\mathbf{v}_p,\ell_p}\!\Bigl(\frac{1}{a}\Log_{\mathbf{u}_p,k_p}(p)\Bigr)
				\,\Log_{\mathbf{v}_q,\ell_q}\!\Bigl(\frac{1}{a}\Log_{\mathbf{u}_q,k_q}(q)\Bigr)\biggr)\Biggr).
			\end{aligned}
		\end{equation}
	\end{definition}
	
	\begin{remark}[Distinction from Logarithmically Conjugated Multiplication]\label{rem:log_conj_mu_H}
		While the formal conjugation $f_a^{-1}(f_a(p) + f_a(q))$ coincides with ordinary multiplication $p \cdot q$ on $\mathbb{R}_{>0}$ and $\mathbb{C}^*$, defining level $m=1$ in $\mathbb{H}$ via $\widetilde{\mathrm{Mu}}[p,q] := \exp\bigl(\Log_{\mathbf{u}_p,k_p}(p) + \Log_{\mathbf{u}_q,k_q}(q)\bigr)$ would be incompatible with classical group multiplication: for non-commuting quaternions ($[p,q] \neq 0$), one has $\exp(\Log p + \Log q) \neq p \cdot q$; moreover, $\widetilde{\mathrm{Mu}}$ would exclude the origin, become artificially commutative by symmetry of addition, and violate associativity already at level $m=1$ whenever angles exceed $\pi$. Ordinary quaternion multiplication $\mathrm{Mu}[p,q] = p \cdot q$ therefore remains the canonical multiplicative foundation of the hierarchy.
	\end{remark}
	
	\subsection{Symmetry Breaking of Commutativity and Associativity in \texorpdfstring{$\mathbb{H}$}{H}}
	
	\begin{theorem}[Criterion for the Loss of Commutativity and Associativity in $\mathbb{H}$]\label{thm:quat_symmetry_breaking}
		Let $p, q, r \in \mathbb{H}^*$ and $a > 0$. With $[A,B] := AB - BA$, the following hold:
		\begin{enumerate}
			\item[(i)] \textbf{Nexumtion ($m=-1$):} For fixed $(\mathbf{u}, k)$, the operation $\mathrm{Ne}_{\mathbf{u},k}^{(a)}$ is commutative ($\mathrm{Ne}_{\mathbf{u},k}^{(a)}[p,q] = \mathrm{Ne}_{\mathbf{u},k}^{(a)}[q,p]$) and associative under nested evaluation with fixed outer branch $(\mathbf{u}, k_{\mathrm{ext}})$:
			\begin{equation}\label{eq:ne_assoc_H}
				\mathrm{Ne}_{\mathbf{u},k_{\mathrm{ext}}}^{(a)}\bigl[\mathrm{Ne}^{(a)}[p,q], r\bigr] = \mathrm{Ne}_{\mathbf{u},k_{\mathrm{ext}}}^{(a)}\bigl[p, \mathrm{Ne}^{(a)}[q,r]\bigr].
			\end{equation}
			However, the coupling to multiplication via $e^{a(p+q)} = e^{ap}e^{aq}$ breaks down in general whenever $[p,q] \neq 0$, since by the Baker--Campbell--Hausdorff formula \cite{hall2015}
			\begin{equation}\label{eq:bch_defect}
				e^{ap} e^{aq} = \exp\!\left(a(p+q) + \frac{a^2}{2}[p,q] + \frac{a^3}{12}\bigl([p,[p,q]] + [q,[q,p]]\bigr) + \dots\right).
			\end{equation}
			In particular, the zero locus $e^{ap} + e^{aq} = 0 \iff e^{ap} e^{-aq} = -1$ is nonlinearly distorted in general for $[p,q] \neq 0$ by the non-vanishing BCH series in \eqref{eq:bch_defect} and departs from the affine condition $p - q = \frac{\mathbf{u}\pi}{a}(2n+1)$. Correspondingly, kaskation ($m=-2$) loses associativity in general when $[p,q] \neq 0$.
			
			\item[(ii)] \textbf{Athiktion ($m=2$) and Holothiktion ($m=3$):} With $L_p := \Log_{\mathbf{u}_p,k_p}(p)$ and $L_q := \Log_{\mathbf{u}_q,k_q}(q)$, on the principal branch we have $\mathrm{At}[p,q] = \mathrm{At}[q,p]$ if and only if $[L_p, L_q] = 0$, i.e., if and only if the imaginary axes are collinear ($\mathbf{u}_p = \pm \mathbf{u}_q$). Under nested principal-branch evaluation ($\mathrm{At}[\mathrm{At}[p,q], r]$ versus $\mathrm{At}[p, \mathrm{At}[q,r]]$), the principal-value exponent difference is
			\begin{equation}\label{eq:at_assoc_diff_H}
				E_{\mathrm{L}} - E_{\mathrm{R}} = \frac{1}{a}\Bigl(\bigl(\Log_{\mathbf{u}_P,0}(P) - \tfrac{1}{a}L_p L_q\bigr) L_r - L_p \bigl(\Log_{\mathbf{u}_Q,0}(Q) - \tfrac{1}{a}L_q L_r\bigr)\Bigr),
			\end{equation}
			where $P := \exp(\frac{1}{a}L_p L_q)$ and $Q := \exp(\frac{1}{a}L_q L_r)$. Consequently, associativity fails in general as soon as crossing the fundamental interval $[0,\pi]$ triggers an angle fold or axis inversion such that $\exp(E_{\mathrm{L}}) \neq \exp(E_{\mathrm{R}})$ \cite{altmann2005,schafer1995}.
		\end{enumerate}
	\end{theorem}
	
	\begin{proof}
		\emph{Part (i):} Since addition in $\mathbb{H}$ is commutative and $\exp\bigl(a\,\mathrm{Ne}_{\mathbf{u},k}^{(a)}[p,q]\bigr) = e^{ap} + e^{aq}$ holds for every $(\mathbf{u}, k) \in S^2 \times \mathbb{Z}$, threefold nesting in either parenthesization yields $\frac{1}{a}\Log_{\mathbf{u},k_{\mathrm{ext}}}(e^{ap} + e^{aq} + e^{ar})$, giving \eqref{eq:ne_assoc_H}. Representation \eqref{eq:bch_defect} is the Baker--Campbell--Hausdorff series in the Lie algebra $(\mathbb{H}, [\cdot,\cdot])$, whose commutator terms vanish identically when $[p,q] = 0$ \cite{hall2015}. From $e^{ap} + e^{aq} = 0 \iff e^{ap} e^{-aq} = -1$, equation \eqref{eq:bch_defect} implies $a(p-q) - \frac{a^2}{2}[p,q] + \dots \in \pi(2\mathbb{Z}+1)S^2$, which remains affine in $p - q$ only for $[p,q] = 0$.
		
		\emph{Part (ii):} From $L_p L_q - L_q L_p = 2(\theta_p + 2\pi k_p)(\theta_q + 2\pi k_q)(\mathbf{u}_p \times \mathbf{u}_q)$, non-trivial angles satisfy $[L_p, L_q] = 0 \iff \mathbf{u}_p \times \mathbf{u}_q = \mathbf{0}$ \cite{kuipers1999}. For threefold nesting on the principal branch, we have $\mathrm{At}[\mathrm{At}[p,q], r] = \exp(E_{\mathrm{L}})$ with $E_{\mathrm{L}} = \frac{1}{a}\Log_{\mathbf{u}_P,0}(P)\,L_r$ and $\mathrm{At}[p, \mathrm{At}[q,r]] = \exp(E_{\mathrm{R}})$ with $E_{\mathrm{R}} = \frac{1}{a}L_p\,\Log_{\mathbf{u}_Q,0}(Q)$. Subtracting and using $(L_p L_q) L_r = L_p (L_q L_r)$ immediately produces \eqref{eq:at_assoc_diff_H}. Once the imaginary angle of $\frac{1}{a}L_p L_q$ leaves $[0,\pi]$, $\Log_{\mathbf{u}_P,0}(P)$ differs from $\frac{1}{a}L_p L_q$ by a non-trivial angle-folding or axis-inversion term that is not cancelled in general by $L_p(\Log_{\mathbf{u}_Q,0}(Q) - \frac{1}{a}L_q L_r)$, leading to $\exp(E_{\mathrm{L}}) \neq \exp(E_{\mathrm{R}})$.
	\end{proof}
	
	\begin{remark}[Formal Analogy with Curvature Concepts]\label{rem:curvature_analogy}
		The commutator defects observed in \eqref{eq:bch_defect} are formally reminiscent of curvature tensors in non-abelian gauge theories (such as the commutator term $[A_\mu, A_\nu]$ of a connection), as associativity of the operation is preserved precisely along commuting subalgebras ($[p,q] = 0$).
	\end{remark}
	
	\begin{example}[Non-Commutativity and Explicit Breakdown of Associativity]\label{ex:quat_ijk_computation}
		Consider the orthogonal quaternion units $\mathbf{i}, \mathbf{j}, \mathbf{k} \in S^2$ with $\mathbf{i}\mathbf{j} = \mathbf{k}$, $\mathbf{j}\mathbf{i} = -\mathbf{k}$, and $\Log_0(\mathbf{i}) = \frac{\pi}{2}\mathbf{i}$, $\Log_0(\mathbf{j}) = \frac{\pi}{2}\mathbf{j}$, $\Log_0(\mathbf{k}) = \frac{\pi}{2}\mathbf{k}$.
		\begin{enumerate}
			\item \textbf{Loss of commutativity of $\mathrm{At}^{(a)}$:} On the principal branch ($k=0$), equation \eqref{eq:def_at_H} gives
			\begin{align*}
				\mathrm{At}_{0,0}^{(a)}[\mathbf{i}, \mathbf{j}]
				&= \exp\!\left(\frac{\pi^2}{4a}\mathbf{i}\mathbf{j}\right)
				= \cos\!\left(\frac{\pi^2}{4a}\right) + \mathbf{k}\sin\!\left(\frac{\pi^2}{4a}\right), \\
				\mathrm{At}_{0,0}^{(a)}[\mathbf{j}, \mathbf{i}]
				&= \exp\!\left(\frac{\pi^2}{4a}\mathbf{j}\mathbf{i}\right)
				= \cos\!\left(\frac{\pi^2}{4a}\right) - \mathbf{k}\sin\!\left(\frac{\pi^2}{4a}\right).
			\end{align*}
			Both results lie on the unit sphere $S^3 \subset \mathbb{H}$ and are conjugates of each other. Under the double-fixed-point calibration $a = \frac{\ln 2}{2}$, we have $\frac{\pi^2}{4a} = \frac{\pi^2}{2\ln 2} \approx 7.11941$, so $\mathrm{At}_{0,0}^{(a)}[\mathbf{i}, \mathbf{j}] \approx 0.6717 + 0.7408\,\mathbf{k} \neq 0.6717 - 0.7408\,\mathbf{k} \approx \mathrm{At}_{0,0}^{(a)}[\mathbf{j}, \mathbf{i}]$.
			
			\item \textbf{Explicit comparison of both parenthesizations for associativity breaking:} Choosing $a = \frac{\pi}{5}$ and the triple $(p, q, r) = (e^{\mathbf{i}}, \mathbf{j}, \mathbf{k})$ with $L_p = \mathbf{i}$, $L_q = \frac{\pi}{2}\mathbf{j}$, and $L_r = \frac{\pi}{2}\mathbf{k}$, the left parenthesization first gives
			\[
			P := \mathrm{At}_{0,0}^{(a)}[e^{\mathbf{i}}, \mathbf{j}] = \exp\!\left(\frac{5}{\pi}\,\mathbf{i}\,\frac{\pi}{2}\mathbf{j}\right) = \exp\!\left(\frac{5}{2}\mathbf{k}\right).
			\]
			Since $\frac{5}{2} < \pi$ lies in the fundamental interval, $\Log_{\mathbf{k},0}(P) = \frac{5}{2}\mathbf{k}$, and the outer operation with $\mathbf{k}$ yields, via $\mathbf{k}^2 = -1$,
			\[
			\mathrm{At}_{0,0}^{(a)}\bigl[\mathrm{At}_{0,0}^{(a)}[e^{\mathbf{i}}, \mathbf{j}], \, \mathbf{k}\bigr]
			= \exp\!\left(\frac{5}{\pi}\left(\frac{5}{2}\mathbf{k}\right)\left(\frac{\pi}{2}\mathbf{k}\right)\right)
			= \exp\!\left(-\frac{25}{4}\right) \approx 0.00193.
			\]
			For the right parenthesization, by contrast, the inner step yields
			\[
			Q := \mathrm{At}_{0,0}^{(a)}[\mathbf{j}, \mathbf{k}] = \exp\!\left(\frac{5}{\pi}\left(\frac{\pi}{2}\mathbf{j}\right)\left(\frac{\pi}{2}\mathbf{k}\right)\right) = \exp\!\left(\frac{5\pi}{4}\mathbf{i}\right).
			\]
			Because $\frac{5\pi}{4} > \pi$ exceeds the fundamental interval, the principal polar representation folds back via $\cos(\frac{5\pi}{4}) + \mathbf{i}\sin(\frac{5\pi}{4}) = \cos(\frac{3\pi}{4}) + (-\mathbf{i})\sin(\frac{3\pi}{4})$ onto the inverted axis $-\mathbf{i}$ with angle $\frac{3\pi}{4} \in (0,\pi)$, so $\Log_{-\mathbf{i},0}(Q) = -\frac{3\pi}{4}\mathbf{i}$. Substituting into the outer operation gives, via $(-\mathbf{i})\mathbf{i} = +1$,
			\[
			\mathrm{At}_{0,0}^{(a)}\bigl[e^{\mathbf{i}}, \, \mathrm{At}_{0,0}^{(a)}[\mathbf{j}, \mathbf{k}]\bigr]
			= \exp\!\left(\frac{5}{\pi}\,\mathbf{i}\,\left(-\frac{3\pi}{4}\mathbf{i}\right)\right)
			= \exp\!\left(+\frac{15}{4}\right) \approx 42.52108 \neq \exp\!\left(-\frac{25}{4}\right).
			\]
			This confirms the breakdown of associativity by direct comparison of both parenthesizations.
		\end{enumerate}
	\end{example}
	
	\begin{example}[Projection of Two Phase Curves onto the Positive Real Half-Axis]\label{ex:oscillation_scalar_athiktion}
		Consider two harmonic phase curves on the unit sphere $S^3 \subset \mathbb{H}$ along a common imaginary axis $\mathbf{u} \in S^2$ ($\mathbf{u}^2 = -1$) with angular frequencies $\omega_1, \omega_2 > 0$:
		\[
		p(t) := \exp(\mathbf{u}\omega_1 t) = \cos(\omega_1 t) + \mathbf{u}\sin(\omega_1 t), \qquad
		q(t) := \exp(\mathbf{u}\omega_2 t) = \cos(\omega_2 t) + \mathbf{u}\sin(\omega_2 t).
		\]
		On the open time interval $I_t := \bigl(0, \frac{\pi}{\max(\omega_1,\omega_2)}\bigr)$, their principal logarithms are $\Log_{\mathbf{u},0}(p(t)) = \mathbf{u}\omega_1 t$ and $\Log_{\mathbf{u},0}(q(t)) = \mathbf{u}\omega_2 t$.
		\begin{enumerate}
			\item \textbf{Complete cancellation of the vector part under athiktion ($m=2$):} Inserting both curves into \eqref{eq:def_at_H}, the product of the two imaginary logarithms eliminates the vector sector identically due to $\mathbf{u}^2 = -1$:
			\begin{equation}\label{eq:at_oscillation_scalar}
				\mathrm{At}_{0,0}^{(a)}\bigl[p(t), q(t)\bigr]
				= \exp\!\left(\frac{1}{a}(\mathbf{u}\omega_1 t)(\mathbf{u}\omega_2 t)\right)
				= \exp\!\left(-\frac{\omega_1 \omega_2}{a}\,t^2\right) \in \mathbb{R}_{>0}
				\qquad (\forall t \in I_t).
			\end{equation}
			Geometrically, athiktion projects two purely oscillating phase curves from the imaginary vector sector identically across the entire interval $I_t$ onto the positive real half-axis $\mathbb{R}_{>0}$ with a Gaussian envelope profile $\exp(-\frac{\omega_1\omega_2}{a}t^2)$.
			
			\item \textbf{Persistence on $S^3$ under multiplication ($m=1$):} Combining the same two curves via ordinary multiplication $\mathrm{Mu}[p(t), q(t)] = p(t) \cdot q(t)$ merely adds their phases in the exponent:
			\begin{equation}\label{eq:mu_oscillation_no_scalar}
				\mathrm{Mu}\bigl[p(t), q(t)\bigr]
				= \exp\bigl(\mathbf{u}(\omega_1 + \omega_2)t\bigr)
				= \cos\bigl((\omega_1 + \omega_2)t\bigr) + \mathbf{u}\sin\bigl((\omega_1 + \omega_2)t\bigr).
			\end{equation}
			For every frequency pair with $\omega_1 + \omega_2 \neq 0$, the imaginary vector component $\mathbf{u}\sin((\omega_1 + \omega_2)t)$ vanishes only at isolated discrete times $t_k = \frac{\pi k}{\omega_1 + \omega_2}$ ($k \in \mathbb{Z}$), never identically on an open interval $I_t$ (and in the degenerate limit $\omega_2 = -\omega_1$ one obtains only the constant $1$). Only the bilinear coupling of logarithms at level $m=2$ effects, via $\mathbf{u}^2 = -1$, the complete transition from the oscillating vector sector into the purely real scalar domain.
		\end{enumerate}
	\end{example}
	
	\subsection{\texorpdfstring{$S^2$}{S\^{}2}-Idempotence Shells in \texorpdfstring{$\mathbb{H}$}{H}}
	
	\begin{theorem}[$S^2$-Idempotence Shells of Athiktion in $\mathbb{H}$]\label{thm:quat_idempotence_spheres}
		A quaternion $u \in \mathbb{H}^*$ satisfies $\mathrm{At}_{(\mathbf{u},k),(\mathbf{u},k)}^{(a)}[u,u] = u$ if and only if either $u \in \{1, e^a\}$ ($n = 0$) or, for some $n \in \mathbb{Z} \setminus \{0\}$, $u$ lies on one of the two two-dimensional idempotence spheres
		\begin{equation}\label{eq:quat_idempotent_spheres}
			\mathcal{I}_{n,\pm} := \Bigl\{ \rho_{n,\pm}\bigl(\cos I_n \pm \mathbf{u}\sgn(n)\sin I_n\bigr) \;\Big|\; \mathbf{u} \in S^2 \Bigr\} \subset \mathbb{H},
		\end{equation}
		where $\rho_{n,\pm} := \exp(\frac{a}{2} \pm R_n)$ and $R_n, I_n$ are given by \eqref{eq:at_idempotent_RI}.
	\end{theorem}
	
	\begin{proof}
		\emph{Necessity (completeness):} Let $u \in \mathbb{H}^*$ be any solution of $\mathrm{At}_{(\mathbf{u},k),(\mathbf{u},k)}^{(a)}[u,u] = u$. Because every quaternion commutes with itself ($[u,u] = 0$), $u$ lies in a commutative subalgebra $\mathbb{C}_{\mathbf{u}} := \spann_{\mathbb{R}}\{1, \mathbf{u}\} \subset \mathbb{H}$ isomorphic to $\mathbb{C}$ for a suitable unit vector $\mathbf{u} \in S^2$ \cite{delanghe1992,guerlebeck2008,kuipers1999}. Since $\mathbb{C}_{\mathbf{u}}$ is closed under $\exp$ and $\Log_{\mathbf{u},k}$, the idempotence equation restricted to $\mathbb{C}_{\mathbf{u}}$ reduces completely to Theorem~\ref{thm:complex_idempotents} with the imaginary unit $\mathbf{u}$ replacing $i$. Consequently, $u$ must either belong to $\{1, e^a\}$ ($n=0$) or take the form $\rho_{n,\pm}\bigl(\cos I_n \pm \mathbf{u}\sgn(n)\sin I_n\bigr) \in \mathcal{I}_{n,\pm}$ for some $n \in \mathbb{Z} \setminus \{0\}$; in particular, no solutions can exist outside $\{1, e^a\} \cup \bigcup_{n \neq 0} (\mathcal{I}_{n,+} \cup \mathcal{I}_{n,-})$.
		
		\emph{Sufficiency (surjectivity onto the 2-spheres):} Conversely, for every $n \in \mathbb{Z} \setminus \{0\}$ and every spatial direction $\mathbf{u} \in S^2$, the algebra isomorphism $\iota_{\mathbf{u}} : \mathbb{C} \to \mathbb{C}_{\mathbf{u}}$, $x + iy \mapsto x + y\mathbf{u}$, intertwines the operations via $\mathrm{At}_{(\mathbf{u},k),(\mathbf{u},k)}^{(a)}[\iota_{\mathbf{u}}(z), \iota_{\mathbf{u}}(z)] = \iota_{\mathbf{u}}(\mathrm{At}_{k,k}^{(a)}[z,z])$. Since $z_{n,\pm}$ is idempotent in $\mathbb{C}$ by Theorem~\ref{thm:complex_idempotents}, $u = \iota_{\mathbf{u}}(z_{n,\pm})$ solves the quaternionic idempotence equation for every $\mathbf{u} \in S^2$, exhausting all of $\mathcal{I}_{n,\pm}$.
	\end{proof}
	
	\begin{remark}[$\mathrm{SO}(3)$ Conjugation Invariance and Antipodal Product Identity]\label{rem:so3_invariance_shells}
		Each idempotence shell $\mathcal{I}_{n,\pm}$ ($n \neq 0$) forms a single $\mathrm{SO}(3)$-orbit under the conjugation action $u \mapsto g u g^{-1}$ of unit quaternions $g \in \mathrm{SU}(2) \cong S^3$, as $g \mathbf{u} g^{-1} \in S^2$ realizes the spatial rotation of the imaginary axis \cite{altmann2005,kuipers1999}. Moreover, the product of two antipodal idempotents $u(\mathbf{u}), u(-\mathbf{u}) \in \mathcal{I}_{n,\pm}$ always equals the squared real shell radius, $u(\mathbf{u}) \cdot u(-\mathbf{u}) = \rho_{n,\pm}^2 = \exp(a \pm 2R_n) \in \mathbb{R}_{>0}$.
	\end{remark}
	
\begin{figure}[htbp]
		\centering
		\begin{tikzpicture}[scale=0.84]
			\draw[-{Stealth[length=2.2mm]}, black!70] (-1.2,0) -- (5.5,0) node[right, font=\small] {$\operatorname{Re}(q) = q_0$};
			\draw[-{Stealth[length=2.2mm]}, black!70] (2.2,-3.3) -- (2.2,3.5) node[above, font=\small] {$q_1\,\mathbf{i}$};
			\draw[-{Stealth[length=2.2mm]}, black!70] (0.5,-1.7) -- (3.9,1.7) node[above right, font=\small] {$q_2\,\mathbf{j}$};
			
			\shade[ball color=blue!15, opacity=0.45] (2.2,0) circle (2.5cm);
			\draw[thick, blue!70!black] (2.2,0) circle (2.5cm);
			
			\draw[thick, dashed, red!75!black] (2.2,0) ellipse (2.5cm and 0.72cm);
			
			\draw[-{Stealth[length=2.0mm]}, thick, blue!80!black] (2.05, 2.5) to[bend right=25] node[above left, font=\scriptsize] {Rotation $\mathbf{u} \in S^2$} (0.15, 1.35);
			\draw[-{Stealth[length=2.0mm]}, thick, blue!80!black] (2.35,-2.5) to[bend right=25] (4.25,-1.35);
			
			\fill[black] (2.2,0) circle (2.0pt) node[below right, font=\scriptsize] {$q_0 = \rho_{1,+}\cos I_1$};
			
			\fill[red!80!black] (2.2, 2.5) circle (2.5pt) node[above right, font=\scriptsize] {$z_{1,+} \in \mathbb{C}_{\mathbf{i}}$};
			\fill[red!80!black] (2.2,-2.5) circle (2.5pt) node[below right, font=\scriptsize] {$z_{-1,+} \in \mathbb{C}_{\mathbf{i}}$};
			
			\fill[blue!80!black] (3.85, 1.35) circle (2.4pt) node[right, font=\scriptsize] {$u \in \mathcal{I}_{1,+}$};
			\draw[-{Stealth[length=1.8mm]}, blue!75!black] (2.2,0) -- (3.85,1.35) node[midway, below right, font=\scriptsize] {$r_{\mathrm{im}}\mathbf{u}$};
		\end{tikzpicture}
		\caption{Geometric inflation of the complex fixed points $z_{\pm 1,+}$ into the two-dimensional idempotence sphere $\mathcal{I}_{1,+} \subset \mathbb{H}$ of radius $r_{\mathrm{im}} = \rho_{1,+}|\sin I_1|$ inside the subspace $\operatorname{span}\{1, \mathbf{i}, \mathbf{j}\}$. Varying the imaginary axis $\mathbf{u} \in S^2$ sweeps the fixed points lying in each complex meridian plane $\mathbb{C}_{\mathbf{u}}$ over a complete 2-sphere.}
		\label{fig:s2_idempotence_shell}
	\end{figure}
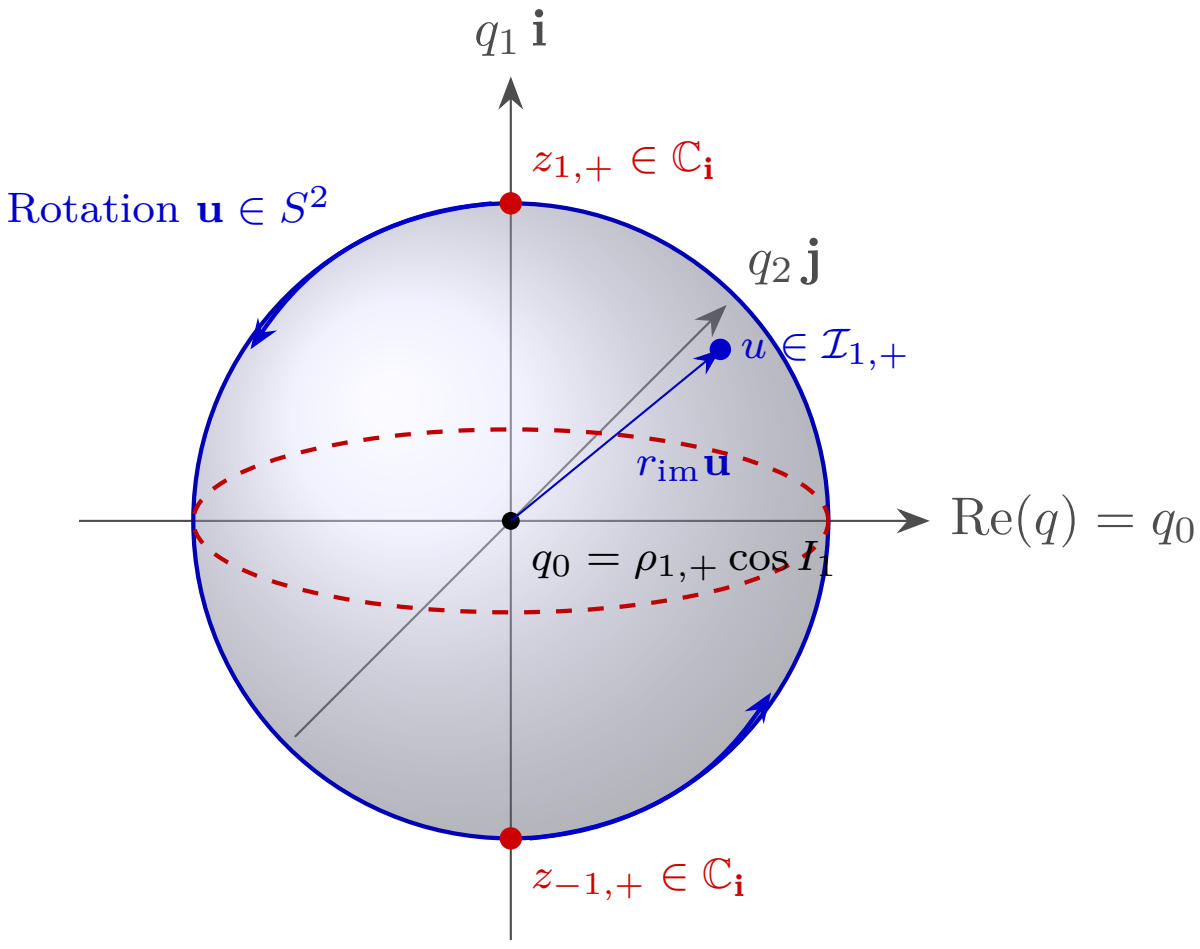

	\begin{example}[Four-Dimensional Sample Point on the Idempotence Sphere $\mathcal{I}_{1,+}$]\label{ex:quat_idempotent_probe}
		Under the calibration $a = \frac{\ln 2}{2}$, choose the space diagonal $\mathbf{u} = \frac{1}{\sqrt{3}}(\mathbf{i} + \mathbf{j} + \mathbf{k}) \in S^2$ and $n = 1$ ($\rho_{1,+} \approx 3.4010$, $\rho_{1,+}\cos I_1 \approx 1.7327$, $\rho_{1,+}\sin I_1 \approx 2.9267$ as in Example~\ref{ex:complex_idempotents_num}). By Theorem~\ref{thm:quat_idempotence_spheres}, the genuinely four-dimensional quaternion
		\[
		u = 1.7327 + \frac{2.9267}{\sqrt{3}}(\mathbf{i} + \mathbf{j} + \mathbf{k}) \approx 1.7327 + 1.6897\,\mathbf{i} + 1.6897\,\mathbf{j} + 1.6897\,\mathbf{k}
		\]
		lies on $\mathcal{I}_{1,+}$ and satisfies $\Log_{\mathbf{u},0}(u) = 1.22406 + 1.03639\,\mathbf{u}$, whence $\mathrm{At}_{(\mathbf{u},0),(\mathbf{u},0)}^{(a)}[u,u] = \exp\bigl(\Log_{\mathbf{u},0}(u) + 2\pi\mathbf{u}\bigr) = u$. Figure~\ref{fig:s2_idempotence_shell} illustrates the geometric embedding of the complex points $z_{1,+}$ and $z_{-1,+}$ into the two-dimensional idempotence sphere $\mathcal{I}_{1,+}$.
	\end{example}
	
	\begin{remark}[Non-Commutativity of Means and Fr\'echet--Karcher Averaging in $\mathbb{H}$]\label{rem:quat_means}
		In \cite{heiber2026a} (Section~2, Theorem~2.1), it was shown that in the commutative setting the quasi-arithmetic means $S_{\mathrm{Op}_m}(x_1,\dots,x_n) = \mathrm{Op}_{m+1}^{(a)}\bigl[\mathrm{Op}_m^{(a)}[x_1,\dots,x_n], \, N_{\mathrm{Op}_{m+1}}(n)\bigr]$ admit an internal operative representation for all $m \ge -1$. Upon passing to the quaternions $\mathbb{H}$, the two-stage mean representation at level $m = -1$,
		\[
		S_{\mathrm{Op}_{-1}}(\mathbf{p}) = \mathrm{Ne}_{\mathbf{u},k}^{(a)}\!\left[\mathrm{Ne}_{\mathbf{u},k}^{(a)}[p_1,\dots,p_n], \, -\frac{1}{a}\ln n\right],
		\]
		remains symmetric with respect to the ordering of arguments due to the commutativity of quaternion addition. By contrast, the geometric-athiktic mean ($m = 1, 2$) based on $\mathrm{At}^{(a)}$ becomes order-dependent in $\mathbb{H}$ for non-collinear quaternions and requires Riemannian Fr\'echet--Karcher averaging on the curved Lie group $\mathrm{SU}(2) \cong S^3$ for order-invariant mean formation \cite{hall2015,karcher1977,pennec2006}.
	\end{remark}
	
	\subsection{Application: Multi-Step Distributivity and BCH Defect in \texorpdfstring{$\mathbb{H}$}{H}}
	\label{subsec:multistep_dist_H}
	
	The structure of the $S^2$-idempotence shells $\mathcal{I}_{n,\pm}$ in Theorem~\ref{thm:quat_idempotence_spheres} relies on the fact that each meridian plane $\mathbb{C}_{\mathbf{u}}$ ($\mathbf{u} \in S^2$) forms a commutative complex subalgebra. Coupling laws between non-adjacent hierarchy levels $\mathrm{Op}_m^{(a)}$ and $\mathrm{Op}_{m+k}^{(a)}$ ($k \ge 2$) therefore trace directly back to this geometry: within a fixed meridian plane $\mathbb{C}_{\mathbf{u}}$, the twisted bridge maps $\Phi_k = f_a^{(k-1)}$ established in \cite{heiber2026b} remain exact, whereas coupling elements with \emph{distinct} directions $\mathbf{u}_p \neq \pm\mathbf{u}_q$ on $S^2$ requires an axis-dependent formulation and generates a Baker--Campbell--Hausdorff defect through non-commutativity.
	
	\begin{definition}[Branch- and Axis-Dependent Bridge Map in $\mathbb{H}$]\label{def:quat_bridge_map}
		For $k \ge 2$ and a tuple of branch parameters $\underline{\alpha} = (\alpha_1, \dots, \alpha_{k-1}) \in (S^2 \times \mathbb{Z})^{k-1}$ with $\alpha_j = (\mathbf{u}_j, k_j)$, we define the \emph{branch-dependent bridge map} by the composition
		\begin{equation}\label{eq:quat_phi_k}
			\Phi_{k; \underline{\alpha}} := f_{a; \alpha_{k-1}} \circ \dots \circ f_{a; \alpha_1},
			\qquad
			\Phi_{1; \emptyset} := \mathrm{id}_{\mathbb{H}^*},
		\end{equation}
		where for each intermediate argument $q \notin \mathbb{R}$ the rotation axis $\mathbf{u}_j = \mathbf{u}_q$ is fixed by the vector part of $q$ and is chosen freely from $S^2$ only along the real axis.
	\end{definition}
	
	\begin{theorem}[Multi-Step Twisted Distributivity in $\mathbb{H}$]\label{thm:quat_multistep_dist}
		Let $m \in \mathbb{Z}$, $k \ge 2$, $a > 0$, and $p, q, r \in \mathbb{H}^*$ lie in the respective domains of levels $m$ and $m+k$.
		\begin{enumerate}
			\item[(i)] \textbf{Impossibility without twisting:} As in the real case \cite{heiber2026b}, for $k \ge 2$ there exists neither an untwisted nor a diagonal multi-step distributivity between $\mathrm{Op}_m^{(a)}$ and $\mathrm{Op}_{m+k}^{(a)}$ in $\mathbb{H}$, since $\mathbb{R}_{>0} \subset \mathbb{H}^*$ already provides a counterexample.
			
			\item[(ii)] \textbf{Exact $\Phi_{k;\underline{\alpha}}$-twisted distributivity for collinear rotation axes:} If $p, q, r$ lie in the same complex subplane $\mathbb{C}_{\mathbf{u}} = \spann_{\mathbb{R}}\{1, \mathbf{u}\}$ ($\mathbf{u} \in S^2$), all intermediate logarithms commute, and for any consistent branch choice $\underline{\alpha}$ both left and right twisted distributivity hold:
			\begin{equation}\label{eq:quat_twisted_dist_collinear}
				\mathrm{Op}_m^{(a)}\Bigl[\Phi_{k;\underline{\alpha}}\bigl(\mathrm{Op}_{m+k}^{(a)}[p,q]\bigr), \, \Phi_{k;\underline{\alpha}}\bigl(\mathrm{Op}_{m+k}^{(a)}[p,r]\bigr)\Bigr]
				= \Phi_{k;\underline{\alpha}}\Bigl(\mathrm{Op}_{m+k}^{(a)}\bigl[p, \, \mathrm{Op}_{m+k-1}^{(a)}[q,r]\bigr]\Bigr).
			\end{equation}
			
			\item[(iii)] \textbf{Non-commutative sector and BCH distributivity defect:} When the imaginary rotation axes are non-collinear ($[p,q] \neq 0$ or $[p,r] \neq 0$), left and right distributivity must be strictly distinguished. In the elementary case $(m, k) = (0, 2)$ (addition $U = +$ and athiktion $O_2 = \mathrm{At}$), on the principal branch ($\underline{\alpha} = 0$, provided all intermediate angles remain in $[0, \pi)$) the exact identity
			\begin{equation}\label{eq:quat_twisted_log_mu}
				\Phi_{2;0}\bigl(\mathrm{At}_{0,0}^{(a)}[p,q]\bigr) + \Phi_{2;0}\bigl(\mathrm{At}_{0,0}^{(a)}[p,r]\bigr)
				= \Phi_{2;0}\Bigl(\mathrm{At}_{0,0}^{(a)}\bigl[p, \, \exp(\Log_0(q) + \Log_0(r))\bigr]\Bigr)
			\end{equation}
			holds; however, passing to the canonical upper operation $\tilde{U} = \mathrm{Op}_1 = \mathrm{Mu}$ (ordinary quaternion multiplication $q \cdot r$, cf.\ Remark~\ref{rem:log_conj_mu_H}) produces a Baker--Campbell--Hausdorff distributivity defect:
			\begin{equation}\label{eq:quat_bch_dist_defect}
				\begin{aligned}
					&\Phi_{2;0}\bigl(\mathrm{At}_{0,0}^{(a)}[p,q]\bigr) + \Phi_{2;0}\bigl(\mathrm{At}_{0,0}^{(a)}[p,r]\bigr)
					- \Phi_{2;0}\bigl(\mathrm{At}_{0,0}^{(a)}[p, \, q \cdot r]\bigr) \\
					&\quad = -\frac{1}{a}\Log_0(p)\!\left(\frac{1}{2}[\Log_0(q), \Log_0(r)] + \frac{1}{12}\bigl([\Log_0(q), [\Log_0(q), \Log_0(r)]] + \dots\bigr)\right).
				\end{aligned}
			\end{equation}
		\end{enumerate}
	\end{theorem}
	
	\begin{proof}
		\emph{Part (i):} Since the hierarchy restricted to $\mathbb{R}_{>0} \subset \mathbb{H}^*$ reduces to the real hierarchy, the impossibility theorem from \cite{heiber2026b} carries over immediately.
		
		\emph{Part (ii):} Since $\mathbb{C}_{\mathbf{u}} \cong \mathbb{C}$ is commutative and $\Phi_{k;\underline{\alpha}}$ leaves $\mathbb{C}_{\mathbf{u}}$ invariant (for a consistent branch choice without axis inversion), equation \eqref{eq:quat_twisted_dist_collinear} follows from $f_{a;\alpha_j}(\mathrm{Op}_r^{(a)}[A,B]) = \mathrm{Op}_{r-1}^{(a)}[f_{a;\alpha_j}(A), f_{a;\alpha_j}(B)]$.
		
		\emph{Part (iii):} As long as the imaginary angles remain in the fundamental interval $[0, \pi)$, we have $\Phi_{2;0}(\exp(W)) = f_{a;0}(\exp(W)) = \frac{1}{a}W$, so $\Phi_{2;0}(\mathrm{At}_{0,0}^{(a)}[p,q]) = \frac{1}{a}\Log_0(p)\Log_0(q)$. Left distributivity of quaternion multiplication yields
		\begin{align*}
			\frac{1}{a}\Log_0(p)\Log_0(q) + \frac{1}{a}\Log_0(p)\Log_0(r)
			&= \frac{1}{a}\Log_0(p)\bigl(\Log_0(q) + \Log_0(r)\bigr) \\
			&= \Phi_{2;0}\Bigl(\mathrm{At}_{0,0}^{(a)}\bigl[p, \exp(\Log_0(q) + \Log_0(r))\bigr]\Bigr),
		\end{align*}
		proving \eqref{eq:quat_twisted_log_mu}. Replacing $\exp(\Log_0(q)+\Log_0(r))$ by the product $q \cdot r = \exp(\Log_0(q))\exp(\Log_0(r))$, the Baker--Campbell--Hausdorff formula \eqref{eq:bch_defect} gives in the exponent
		\[
		\Log_0(q \cdot r) = \Log_0(q) + \Log_0(r) + \frac{1}{2}[\Log_0(q), \Log_0(r)] + \dots,
		\]
		and subtraction immediately yields \eqref{eq:quat_bch_dist_defect}.
	\end{proof}
	
	\begin{example}[Collinear Twisting and Non-Collinear BCH Defect for $(m,k) = (0,2)$ in $\mathbb{H}$]\label{ex:quat_multistep_bch}
		Under the double-fixed-point calibration $a = \frac{\ln 2}{2}$ ($f_{a;0}(w) = \frac{2}{\ln 2}\Log_0(w)$), we illustrate both regimes of Theorem~\ref{thm:quat_multistep_dist} for addition ($m=0$) and athiktion ($m=2$):
		\begin{enumerate}
			\item \textbf{Exact $\Phi_{2;0}$-twisted distributivity on the meridian plane $\mathbb{C}_{\mathbf{i}}$:} Choosing the three collinear quaternions
			\[
			p = 2, \qquad q = 2\,e^{\mathbf{i}\pi/6}, \qquad r = 4\,e^{\mathbf{i}\pi/3}
			\]
			in $\mathbb{C}_{\mathbf{i}}$, as in Example~\ref{ex:complex_multistep_dist} we have $\frac{1}{a}\Log_0(2) = 2$, so the left-hand side evaluates to
			\begin{align*}
				\Phi_{2;0}\bigl(\mathrm{At}_{0,0}^{(a)}[2,q]\bigr) + \Phi_{2;0}\bigl(\mathrm{At}_{0,0}^{(a)}[2,r]\bigr)
				&= \Phi_{2;0}\bigl(4\,e^{\mathbf{i}\pi/3}\bigr) + \Phi_{2;0}\bigl(16\,e^{\mathbf{i}2\pi/3}\bigr) \\
				&= 12 + \frac{2\pi}{\ln 2}\,\mathbf{i}.
			\end{align*}
			This matches the right-hand side identically:
			\[
			\Phi_{2;0}\bigl(\mathrm{At}_{0,0}^{(a)}[2, q \cdot r]\bigr)
			= \Phi_{2;0}\bigl(64\,e^{\mathbf{i}\pi}\bigr)
			= 12 + \frac{2\pi}{\ln 2}\,\mathbf{i}
			\]
			(whereas without twisting, $4\,e^{\mathbf{i}\pi/3} + 16\,e^{\mathbf{i}2\pi/3} = -6 + 10\sqrt{3}\,\mathbf{i} \neq -64 = 64\,e^{\mathbf{i}\pi}$).
			
			\item \textbf{Orthogonal quaternions and BCH distributivity defect:} Choosing instead $p = e^{\mathbf{i}}$, $q = e^{\mathbf{j}}$, and $r = e^{\mathbf{k}}$ with $\Log_0(p) = \mathbf{i}$, $\Log_0(q) = \mathbf{j}$, and $\Log_0(r) = \mathbf{k}$, since $\frac{1}{a} = \frac{2}{\ln 2} \approx 2.8854 < \pi$, all intermediate angles lie in $(0, \pi)$, giving
			\[
			\Phi_{2;0}\bigl(\mathrm{At}_{0,0}^{(a)}[p,q]\bigr) + \Phi_{2;0}\bigl(\mathrm{At}_{0,0}^{(a)}[p,r]\bigr)
			= \frac{1}{a}\mathbf{k} - \frac{1}{a}\mathbf{j}
			= \frac{1}{a}(\mathbf{k} - \mathbf{j}),
			\]
			matching the right-hand side of \eqref{eq:quat_twisted_log_mu}. When exponent addition is replaced by $q \cdot r = e^{\mathbf{j}}e^{\mathbf{k}}$, the commutator $[\mathbf{j}, \mathbf{k}] = 2\mathbf{i} \neq 0$ yields at leading order in \eqref{eq:quat_bch_dist_defect} the real scalar BCH distributivity defect
			\[
			-\frac{1}{2a}\mathbf{i}[\mathbf{j}, \mathbf{k}] = +\frac{1}{a}.
			\]
		\end{enumerate}
	\end{example}
	
	Table~\ref{tab:comparison_R_C_H} summarizes the structural transition upon ascending from $\mathbb{R}$ through $\mathbb{C}$ to the quaternions $\mathbb{H}$.
	
	\begin{table}[htbp]
		\centering
		\caption{Structural comparison of the operation hierarchy across the number systems $\mathbb{R}$, $\mathbb{C}$, and $\mathbb{H}$.}
		\label{tab:comparison_R_C_H}
		\vspace{0.5em}
		\resizebox{\linewidth}{!}{%
			\begin{tabular}{@{}llll@{}}
				\toprule
				\textbf{Structural Property} & \textbf{Real Numbers $\mathbb{R}$} & \textbf{Complex Numbers $\mathbb{C}$} & \textbf{Quaternions $\mathbb{H}$} \\
				\midrule
				Branch parameter set & trivial ($\{0\}$) & discrete ($\mathbb{Z}$) & continuous ($S^2 \times \mathbb{Z}$) \\
				Commutativity of $\mathrm{At}^{(a)}$ & globally satisfied & globally satisfied & iff $\mathbf{u}_p \times \mathbf{u}_q = \mathbf{0}$ \\
				Associativity of $\mathrm{At}^{(a)}$ & globally satisfied & up to branch transitions & branch and axis transitions \\
				Multi-step distributivity & exact under $\Phi_k = f_a^{(k-1)}$ & exact under branch-$\Phi_{k;\underline{k}}$ & exact on $\mathbb{C}_{\mathbf{u}}$; BCH defect otherwise \\
				Zero locus of $e^{ap} + e^{aq}$ & empty in $\mathbb{R}^2$ & affine hyperplanes in $\mathbb{C}^2$ & BCH-distorted in general for $[p,q] \neq 0$ \\
				Idempotents of $\mathrm{At}^{(a)}$ & 2 points ($\{1, e^a\}$) & discrete spiral family $z_{n,\pm}$ & 2 points + $S^2$-spheres $\mathcal{I}_{n,\pm}$ \\
				\bottomrule
			\end{tabular}%
		}
	\end{table}
	
	\section{Conclusion and Outlook}
	\label{sec:conclusion}
	
	The step-by-step extension of the iterated logarithmic operation hierarchy along $\mathbb{R} \longrightarrow \mathbb{C} \longrightarrow \mathbb{H}$ reveals a clear structural compensation principle: while ascending through the number systems progressively sacrifices algebraic uniqueness and symmetry properties (first the uniqueness of logarithmic branches in $\mathbb{C}$, then commutativity and global associativity in $\mathbb{H}$), the solution space of the idempotence equation unfolds into higher dimensions:
	\begin{equation}\label{eq:conclusion_chain}
		\{1, e^a\} \subset \mathbb{R}
		\quad \longrightarrow \quad
		\{z_{n,\pm}\}_{n \in \mathbb{Z}} \subset \mathbb{C}^*
		\quad \longrightarrow \quad
		\{\mathcal{I}_{n,\pm}\}_{n \in \mathbb{Z}\setminus\{0\}} \subset \mathbb{H}^*.
	\end{equation}
	From the two zero-dimensional real fixed points $\{1, e^a\}$ of athiktion, a countably infinite spiral family of complex idempotents $z_{n,\pm}$ emerges in the complex plane (Theorem~\ref{thm:complex_idempotents}), which upon passing to the quaternions under the enlargement of the branch parameter set from $\mathbb{Z}$ to $S^2 \times \mathbb{Z}$ inflates into two-dimensional $S^2$-idempotence shells $\mathcal{I}_{n,\pm}$ realized as $\mathrm{SO}(3)$ conjugation orbits (Theorem~\ref{thm:quat_idempotence_spheres}).
	
	Two directions appear particularly promising for future investigation: first, a detailed classification of signature splittings in general real Clifford algebras $Cl_{p,q}$ \cite{delanghe1992,hestenes2015,lounesto2001} (elliptic rotation spheres, hyperbolic boost planes, and nilpotent zero divisors); and second, the dynamics of iterated branch transitions on the Riemann sphere $\widehat{\mathbb{C}}$ \cite{baker1984} together with symmetric Fr\'echet--Karcher means on $S^3$ \cite{karcher1977,pennec2006}.
	
	\section*{Acknowledgments}
	I dedicate this article to my two sons, Haibo and Tobias.

\end{document}